\documentclass[11pt]{amsart}
\usepackage[utf8]{inputenc}
\usepackage[T1]{fontenc}
\usepackage{lmodern}
\usepackage{amsmath,amssymb,amsthm,mathtools}
\usepackage[margin=2.7cm]{geometry}
\usepackage{enumitem}
\usepackage[colorlinks=true,linkcolor=blue,citecolor=blue,urlcolor=blue]{hyperref}

\newtheorem{theorem}{Theorem}[section]
\newtheorem{lemma}[theorem]{Lemma}
\newtheorem{proposition}[theorem]{Proposition}
\newtheorem{corollary}[theorem]{Corollary}
\theoremstyle{definition}

\newtheorem{example}[theorem]{Example}
\theoremstyle{remark}
\newtheorem{remark}[theorem]{Remark}
\numberwithin{equation}{section}
\newcommand{\E}{\mathbb{E}}
\newcommand{\Sph}{\mathbb{S}}
\newcommand{\Ric}{\operatorname{Ric}}
\newcommand{\Scal}{\operatorname{Scal}}
\newcommand{\tr}{\operatorname{tr}}
\newcommand{\Id}{I}
\newcommand{\spn}{\operatorname{span}}
\newcommand{\sgn}{\operatorname{sgn}}
\newcommand{\ip}[2]{\langle #1,#2\rangle}

\title[Biconservative hypersurfaces with non-diagonalizable shape operator]{On biconservative hypersurfaces with non-diagonalizable shape operator in the Minkowski space $\E^5_1$}

\author{Z\"ulal Derin Yaqub}
\address{Department of Mathematics, Faculty of Science and Letters, Istanbul Technical University, Istanbul, T\"urkiye}
\email{derinzulal@gmail.com}
\thanks{ORCID: Z.~Derin Yaqub 0000-0001-9712-0428; N.~C.~Turgay 0000-0002-0171-3876.}


\begin{document}

\begin{abstract}
	In this paper, we investigate biconservative Lorentzian hypersurfaces 
	in the Minkowski space $E^5_1$ whose shape operator is 
	non-diagonalizable, with a triple real eigenvalue $\lambda$ and a 
	simple eigenvalue $\mu$. We show that, under suitable conditions, 
	biconservativity implies $\mu=-\lambda$, and the corresponding 
	unit principal vector field $e_1$ is geodesic.
	We then consider a broader class of hypersurfaces characterized 
	by a geodesic principal direction $e_1$ and a smooth functional 
	relation between $\lambda$ and $\mu$. Using the Codazzi and Gauss 
	equations, we determine the behavior of the principal curvatures, 
	the Ricci operator, and the scalar curvature. We further prove 
	that, under a density assumption, the shape operator is uniquely 
	determined by the induced metric.
	Our main result establishes that any two isometric immersions 
	in this class differ by an ambient isometry. We also derive 
	consequences concerning flatness, minimality, and linear 
	Weingarten hypersurfaces, and finally construct an explicit 
	family of examples.
\end{abstract}

\maketitle

\section{Introduction}\label{sec:intro}

Hypersurfaces whose principal curvatures satisfy a prescribed relation form one of the classical topics of submanifold geometry. Two families are particularly important. The first consists of the \emph{Weingarten surfaces}, whose principal curvatures satisfy a functional relation $W(k_1,k_2)=0$ \cite{Weingarten1861,Lopez2008a,Lopez2008b,RosenbergSaEarp1994,SaEarpToubiana1999,Yoon2005,Dursun2020}. The second consists of the \emph{rotational hypersurfaces}. The shape operator of a rotational hypersurface is $S=\operatorname{diag}(k_1,k_2,\dots,k_2)$ in a suitable orthonormal frame, its principal curvatures satisfy $k_1=f(k_2)$, and the principal direction $e_1$ tangent to the profile curve is geodesic, $\nabla_{e_1}e_1=0$. Conversely, do Carmo and Dajczer \cite{doCarmoDajczer1983} showed that, under suitable conditions, these properties characterize rotational hypersurfaces in space forms, and this characterization was later extended to product spaces \cite{DillenFastenakelsVanderVeken2009}. Rotational hypersurfaces can therefore be regarded as the natural higher-dimensional counterparts of Weingarten surfaces.

The shape operator of a Riemannian hypersurface is always diagonalizable. For a Lorentzian hypersurface of the Minkowski space the induced metric is indefinite, and the shape operator may contain Jordan blocks that do not occur in Riemannian geometry. Magid \cite{Magid1985} classified the possible canonical forms, but explicit examples of hypersurfaces realizing the non-diagonalizable forms are rare in the literature \cite{KayhanTurgay2023}.

In \cite{DerinYaqubTurgay2026} we removed the diagonalizability condition from the characterization above and studied hypersurfaces $M^4_1\subset\E^5_1$ whose shape operator has a $3\times3$ Jordan block (Case~(iii) of Magid's classification), with $\lambda=f(\mu)$ and $\nabla_{e_1}e_1=0$. In the present paper we treat the remaining real non-diagonalizable case with a simple eigenvalue, namely the case in which the shape operator has, with respect to a pseudo-orthonormal frame $\{e_1,e_2,e_3,e_4\}$, the canonical form
\begin{equation}\label{eq:S}
Se_1=\mu e_1,\qquad Se_2=\lambda e_2,\qquad Se_3=e_2+\lambda e_3,\qquad Se_4=\lambda e_4,\qquad \lambda\neq\mu .
\end{equation}
Thus $\lambda$ is a triple eigenvalue with a two-dimensional eigenspace $\spn\{e_2,e_4\}$, which is Case~(ii) of Magid's classification.

A further motivation comes from biconservative hypersurfaces, that is, hypersurfaces with divergence-free stress-bienergy tensor \cite{Jiang1987,HasanisVlachos1995,CaddeoMontaldoOniciucPiu2014}. Biconservative hypersurfaces with non-diagonalizable shape operator were studied in $\E^4_1$ by Kayhan and Turgay \cite{KayhanTurgay2023}. In Section~\ref{sec:bicons} we show that a biconservative hypersurface with shape operator \eqref{eq:S}, whose mean curvature has nowhere vanishing gradient in the direction of $e_1$, automatically satisfies $\lambda=-\mu$ and $\nabla_{e_1}e_1=0$. This leads us to the class described by \eqref{eq:S} together with $\lambda=f(\mu)$ and $\nabla_{e_1}e_1=0$, which is a common generalization of rotational and Weingarten hypersurfaces.

The paper is organized as follows. Section~\ref{sec:prelim} collects the basic facts and fixes the sign conventions. In Section~\ref{sec:structure} we solve the Codazzi equations (Lemma~\ref{lem:LemmaA}) and write the Levi-Civita connection and the Lie brackets of the adapted frame. Section~\ref{sec:bicons} contains the result on biconservative hypersurfaces. In Section~\ref{sec:ricci} we compute the Ricci operator and the scalar curvature. Section~\ref{sec:uniqueness} contains the intrinsic determination of $\lambda$, $\mu$ and $S$ (Proposition~\ref{prop:Sintrinsic}), the normalization of the adapted frame (Proposition~\ref{prop:frame}) and the uniqueness theorem (Theorem~\ref{thm:uniqueness}). Section~\ref{sec:consequences} treats flat, minimal, linear Weingarten and biconservative members of the class. In Section~\ref{sec:examples} we construct an explicit family of examples. The long algebraic computations (the Codazzi equations in Lemma~\ref{lem:LemmaA}, the connection \eqref{eq:LC}, the brackets \eqref{eq:brackets}, the Ricci operator in Proposition~\ref{prop:Ricci}, the identity in Lemma~\ref{lem:Gaussid} and the examples in Section~\ref{sec:examples}) were also checked with computer algebra.

\section{Preliminaries}\label{sec:prelim}

\subsection{Basic definitions and sign conventions}

Let $\E^5_1$ denote the Minkowski space $\mathbb{R}^5$ with the metric $\bar g=\ip{\cdot}{\cdot}=-dx_1^2+\sum_{i=2}^5dx_i^2$, and let $M$ be a $4$-dimensional Lorentzian hypersurface of $\E^5_1$ with induced metric $g=\ip{\cdot}{\cdot}$ and Levi-Civita connection $\nabla$. Since $M$ is Lorentzian, its unit normal $\xi$ is spacelike, that is, $\varepsilon=\ip{\xi}{\xi}=1$. The Gauss and Weingarten formulas read
\[
\bar\nabla_XY=\nabla_XY+h(X,Y),\qquad \bar\nabla_X\xi=-SX,
\]
where $h$ is the second fundamental form and $S$ the shape operator, related by $\ip{h(X,Y)}{\xi}=\ip{SX}{Y}$. The mean curvature is $H=\frac14\tr S$.

We use the curvature tensor $R(X,Y)Z=\nabla_X\nabla_YZ-\nabla_Y\nabla_XZ-\nabla_{[X,Y]}Z$. Since $\E^5_1$ is flat, the Gauss and Codazzi equations are
\begin{align}
R(X,Y)Z&=\varepsilon\big(\ip{SY}{Z}SX-\ip{SX}{Z}SY\big),\qquad \varepsilon=1,\label{eq:Gauss}\\
(\nabla_Xh)(Y,Z)&=(\nabla_Yh)(X,Z),\label{eq:Codazzi}
\end{align}
where $(\nabla_Xh)(Y,Z)=X\big(h(Y,Z)\big)-h(\nabla_XY,Z)-h(Y,\nabla_XZ)$. Equivalently, \eqref{eq:Codazzi} says that $(\nabla_XS)Y=(\nabla_YS)X$. The Ricci tensor is $\Ric(Y,Z)=\tr\big(X\mapsto R(X,Y)Z\big)$, the Ricci operator is defined by $\ip{\Ric X}{Y}=\Ric(X,Y)$, and the scalar curvature is $\Scal=\tr\Ric$.

\subsection{Pseudo-orthonormal frames and connection forms}

A frame field $\{e_1,e_2,e_3,e_4\}$ on $M$ is called \emph{pseudo-orthonormal} if
\begin{equation}\label{eq:frame}
\ip{e_1}{e_1}=\ip{e_4}{e_4}=1,\qquad \ip{e_2}{e_3}=-1,
\end{equation}
and all other inner products vanish. In particular $e_2$ and $e_3$ are null. Every tangent vector can then be written as
\[
X=\ip{X}{e_1}e_1-\ip{X}{e_3}e_2-\ip{X}{e_2}e_3+\ip{X}{e_4}e_4 .
\]
For a function $f$ this gives $\nabla f=e_1(f)e_1-e_3(f)e_2-e_2(f)e_3+e_4(f)e_4$, so that
\begin{equation}\label{eq:gradparallel}
\nabla f\parallel e_1\iff e_2(f)=e_3(f)=e_4(f)=0 .
\end{equation}
The connection forms are defined by $\omega_{ij}(X)=\ip{\nabla_Xe_i}{e_j}$; they satisfy $\omega_{ij}=-\omega_{ji}$, and
\begin{equation}\label{eq:nabla}
\begin{aligned}
\nabla_{X}e_1&=-\omega_{13}(X)e_2-\omega_{12}(X)e_3+\omega_{14}(X)e_4,\\
\nabla_{X}e_2&=-\omega_{12}(X)e_1-\omega_{23}(X)e_2+\omega_{24}(X)e_4,\\
\nabla_{X}e_3&=-\omega_{13}(X)e_1+\omega_{23}(X)e_3+\omega_{34}(X)e_4,\\
\nabla_{X}e_4&=-\omega_{14}(X)e_1+\omega_{34}(X)e_2+\omega_{24}(X)e_3 .
\end{aligned}
\end{equation}
In a pseudo-orthonormal frame the Ricci operator is
\begin{equation}\label{eq:Ricframe}
\Ric(X)=R(X,e_1)e_1+R(X,e_4)e_4-R(X,e_2)e_3-R(X,e_3)e_2 .
\end{equation}

\subsection{Canonical forms of the shape operator}

\begin{lemma}[Magid \cite{Magid1985}]\label{lem:Magid}
Let $S$ be a self-adjoint endomorphism of a $4$-dimensional Lorentzian vector space. Then $S$ takes one of four canonical forms: (i) $S$ is diagonalizable; (ii) $S$ has a $2\times2$ Jordan block acting on a null pair; (iii) $S$ has a $3\times3$ Jordan block; (iv) $S$ has a pair of complex conjugate eigenvalues.
\end{lemma}

The form \eqref{eq:S} belongs to Case~(ii): $e_2,e_3$ is a null pair, $(S-\lambda\Id)e_3=e_2$, $(S-\lambda\Id)e_2=0$, so $\lambda$ has algebraic multiplicity three and geometric multiplicity two, and $\ker(S-\lambda\Id)=\spn\{e_2,e_4\}$. The operator in \eqref{eq:S} is self-adjoint: $\ip{Se_2}{e_3}=-\lambda=\ip{e_2}{Se_3}$ and $\ip{Se_3}{e_3}=\ip{e_2}{e_3}=-1$.

\subsection{The fundamental theorem of hypersurfaces}

\begin{theorem}[\cite{ONeill1983,Dajczer1990}]\label{thm:fundamental}
Let $(\Omega,g)$ be a simply connected $n$-dimensional Lorentzian manifold and let $S$ be a $g$-symmetric $(1,1)$-tensor field on $\Omega$ satisfying the Gauss and Codazzi equations \eqref{eq:Gauss}, \eqref{eq:Codazzi} with $\varepsilon=1$. Then there exists an isometric immersion $\psi\colon(\Omega,g)\to\E^{n+1}_1$ whose shape operator is $S$. Moreover, if $(\Omega,g)$ is connected and $\psi,\tilde\psi$ are two isometric immersions into $\E^{n+1}_1$ with spacelike unit normals whose shape operators coincide, then $\tilde\psi=\tau\circ\psi$ for an isometry $\tau$ of $\E^{n+1}_1$.
\end{theorem}

\subsection{Biconservative hypersurfaces}

A hypersurface is called \emph{biconservative} if its stress-bienergy tensor is divergence free \cite{Jiang1987,CaddeoMontaldoOniciucPiu2014}. For a hypersurface of a pseudo-Euclidean space with unit normal $\xi$, $\varepsilon=\ip{\xi}{\xi}$ and $H=\frac1n\tr S$, this is equivalent to
\begin{equation}\label{eq:bicons}
2S(\nabla H)+n\varepsilon H\nabla H=0
\end{equation}
\cite{HasanisVlachos1995,UpadhyayTurgay2016,KayhanTurgay2023}. In our setting $n=4$ and $\varepsilon=1$, so \eqref{eq:bicons} reads $S(\nabla H)=-2H\nabla H$. A biconservative hypersurface is called \emph{proper} if $\nabla H$ vanishes nowhere.

\section{The structure equations}\label{sec:structure}

\subsection{Setting}
Throughout the paper $M$ is a Lorentzian hypersurface of $\E^5_1$ and $\{e_1,e_2,e_3,e_4\}$ is a pseudo-orthonormal frame satisfying \eqref{eq:frame}. We consider the following assumptions.
\begin{enumerate}[label=\textbf{(A\arabic*)},leftmargin=3.2em]
\item $M$ is connected and the frame fields are smooth.
\item The shape operator has the form \eqref{eq:S} with smooth functions $\lambda,\mu$, and $\lambda-\mu$ vanishes nowhere.
\item There exists a smooth function $f$ such that $\lambda=f(\mu)$.
\item $e_1$ is geodesic, that is, $\nabla_{e_1}e_1=0$.
\end{enumerate}
Assumption (A2) is pointwise and algebraic; (A3) and (A4) are the two conditions taken over from rotational hypersurfaces. We also use the set
\begin{equation}\label{eq:U}
U=\{p\in M:\ \lambda(p)\neq0\}.
\end{equation}

By \eqref{eq:S}, the second fundamental form $h(X,Y)=\ip{SX}{Y}\xi$ is given by
\begin{equation}\label{eq:h}
h(e_1,e_1)=\mu\xi,\qquad h(e_2,e_3)=-\lambda\xi,\qquad h(e_3,e_3)=-\xi,\qquad h(e_4,e_4)=\lambda\xi,
\end{equation}
and all other components vanish.

On $e_1^\perp=\spn\{e_2,e_3,e_4\}$ we put
\begin{equation}\label{eq:B}
B:=S|_{e_1^\perp}-\lambda\Id .
\end{equation}
Then $Be_3=e_2$, $Be_2=Be_4=0$, so that $B\neq0$ and $B^2=0$. For $X=x_2e_2+x_3e_3+x_4e_4$ we have $BX=x_3e_2$ and therefore
\begin{equation}\label{eq:Bneg}
\ip{BX}{X}=-x_3^2\le0 .
\end{equation}

\subsection{The Codazzi equations}

We first record the Codazzi equations that do not involve (A3) and (A4).

\begin{lemma}\label{lem:Codazzi1a1}
Assume (A2). Then for every $X\perp e_1$
\begin{equation}\label{eq:Xmu}
X(\mu)=\ip{(\mu\Id-S)X}{\nabla_{e_1}e_1}.
\end{equation}
Equivalently,
\begin{equation}\label{eq:eamu}
e_2(\mu)=(\mu-\lambda)\,\omega_{12}(e_1),\qquad e_3(\mu)=(\mu-\lambda)\,\omega_{13}(e_1)-\omega_{12}(e_1),\qquad e_4(\mu)=(\mu-\lambda)\,\omega_{14}(e_1).
\end{equation}
\end{lemma}

\begin{proof}
By the Codazzi equation, $\ip{(\nabla_{e_1}S)X}{e_1}=\ip{(\nabla_XS)e_1}{e_1}$. Since $\ip{e_1}{e_1}=1$ and $\ip{\nabla_Xe_1}{e_1}=0$, the right-hand side equals
$\ip{\nabla_X(\mu e_1)-S\nabla_Xe_1}{e_1}=X(\mu)$.
Since $\nabla_{e_1}S$ is self-adjoint, the left-hand side equals
\[
\ip{X}{(\nabla_{e_1}S)e_1}=\ip{X}{e_1(\mu)e_1+(\mu\Id-S)\nabla_{e_1}e_1}=\ip{(\mu\Id-S)X}{\nabla_{e_1}e_1},
\]
which gives \eqref{eq:Xmu}. Putting $X=e_2,e_3,e_4$ and using $\nabla_{e_1}e_1=-\omega_{13}(e_1)e_2-\omega_{12}(e_1)e_3+\omega_{14}(e_1)e_4$ from \eqref{eq:nabla}, we obtain \eqref{eq:eamu}.
\end{proof}

\begin{corollary}\label{cor:geodesic}
Under (A2), $e_1$ is geodesic if and only if $\nabla\mu\parallel e_1$, that is,
\[
\nabla_{e_1}e_1=0\iff e_2(\mu)=e_3(\mu)=e_4(\mu)=0 .
\]
\end{corollary}

\begin{proof}
The vector field $\nabla_{e_1}e_1$ is orthogonal to $e_1$, and $\mu\Id-S$ is invertible on $e_1^\perp$ because $\lambda\neq\mu$. Hence, by \eqref{eq:Xmu}, $\nabla_{e_1}e_1=0$ if and only if $X(\mu)=0$ for all $X\perp e_1$. The last condition is $\nabla\mu\parallel e_1$ by \eqref{eq:gradparallel}.
\end{proof}

\begin{corollary}\label{cor:onlye1}
Under (A2)--(A4), the principal curvatures vary only along $e_1$:
\[
e_a(\lambda)=e_a(\mu)=0,\qquad a=2,3,4 .
\]
\end{corollary}

\begin{proof}
By (A4) and Corollary~\ref{cor:geodesic}, $e_a(\mu)=0$. By (A3), $e_a(\lambda)=f'(\mu)e_a(\mu)=0$.
\end{proof}

The remaining Codazzi equations can now be solved completely. We write
\begin{equation}\label{eq:nu}
\nu:=\omega_{12}(e_3);
\end{equation}
by Lemma~\ref{lem:LemmaA} below, $\nu=-(\lambda-\mu)\,\omega_{13}(e_3)-2\,\omega_{23}(e_1)$.

\begin{lemma}\label{lem:LemmaA}
Under (A2)--(A4) the Codazzi equations are equivalent to the following relations:
\begin{align}
&e_a(\mu)=e_a(\lambda)=0\quad(a=2,3,4),\qquad \omega_{12}(e_1)=\omega_{13}(e_1)=\omega_{14}(e_1)=0,\label{eq:A1}\\
&\omega_{12}(e_2)=\omega_{14}(e_2)=\omega_{23}(e_2)=\omega_{24}(e_2)=\omega_{12}(e_4)=\omega_{24}(e_4)=0,\label{eq:A2}\\
&\omega_{24}(e_3)=2\,\omega_{23}(e_4),\qquad \omega_{13}(e_4)=\omega_{14}(e_3),\qquad \omega_{24}(e_1)=-(\lambda-\mu)\,\omega_{14}(e_3),\label{eq:A3}\\
&\omega_{12}(e_3)=\omega_{13}(e_2)=-\omega_{14}(e_4)=\nu=-(\lambda-\mu)\,\omega_{13}(e_3)-2\,\omega_{23}(e_1),\label{eq:A4}\\
&e_1(\lambda)=(\lambda-\mu)\,\nu=-(\lambda-\mu)\big[(\lambda-\mu)\,\omega_{13}(e_3)+2\,\omega_{23}(e_1)\big].\label{eq:A5}
\end{align}
The connection forms
\[
\omega_{13}(e_3),\ \omega_{14}(e_3),\ \omega_{23}(e_1),\ \omega_{23}(e_3),\ \omega_{23}(e_4),\ \omega_{34}(e_1),\ \omega_{34}(e_2),\ \omega_{34}(e_3),\ \omega_{34}(e_4)
\]
are not restricted by the Codazzi equations.
\end{lemma}

\begin{proof}
The relations \eqref{eq:A1} follow from (A4) and Corollary~\ref{cor:onlye1}. Using \eqref{eq:h}, \eqref{eq:nabla} and \eqref{eq:A1}, the components of the Codazzi equation $(\nabla_{e_i}h)(e_j,e_k)-(\nabla_{e_j}h)(e_i,e_k)=0$ which do not vanish identically are, up to the factor $\xi$:
{\small
\[
\begin{array}{ll}
(1,2,2):\ (\lambda-\mu)\,\omega_{12}(e_2), & (1,2,3):\ -e_1(\lambda)+\omega_{12}(e_2)+(\lambda-\mu)\,\omega_{13}(e_2),\\[2pt]
(1,2,4):\ (\lambda-\mu)\,\omega_{14}(e_2), & (1,3,2):\ -e_1(\lambda)+(\lambda-\mu)\,\omega_{12}(e_3),\\[2pt]
(1,3,3):\ \omega_{12}(e_3)+(\lambda-\mu)\,\omega_{13}(e_3)+2\,\omega_{23}(e_1), & (1,3,4):\ (\lambda-\mu)\,\omega_{14}(e_3)+\omega_{24}(e_1),\\[2pt]
(1,4,2):\ (\lambda-\mu)\,\omega_{12}(e_4), & (1,4,3):\ \omega_{12}(e_4)+(\lambda-\mu)\,\omega_{13}(e_4)+\omega_{24}(e_1),\\[2pt]
(1,4,4):\ e_1(\lambda)+(\lambda-\mu)\,\omega_{14}(e_4), & (2,3,1):\ -\omega_{12}(e_2)+(\lambda-\mu)\big(\omega_{12}(e_3)-\omega_{13}(e_2)\big),\\[2pt]
(2,3,3):\ 2\,\omega_{23}(e_2), & (2,3,4),\,(2,4,3):\ \omega_{24}(e_2),\\[2pt]
(2,4,1):\ (\lambda-\mu)\big(\omega_{12}(e_4)-\omega_{14}(e_2)\big), & (3,4,1):\ \omega_{12}(e_4)+(\lambda-\mu)\big(\omega_{13}(e_4)-\omega_{14}(e_3)\big),\\[2pt]
(3,4,3):\ -2\,\omega_{23}(e_4)+\omega_{24}(e_3), & (3,4,4):\ -\omega_{24}(e_4).
\end{array}
\]}
Here $(i,j,k)$ refers to the component with $X=e_i$, $Y=e_j$, $Z=e_k$. Since $\lambda\neq\mu$, the equations $(1,2,2)$, $(1,2,4)$, $(1,4,2)$, $(2,3,3)$, $(2,3,4)$ and $(3,4,4)$ give \eqref{eq:A2}. Then $(3,4,3)$ gives $\omega_{24}(e_3)=2\omega_{23}(e_4)$, $(3,4,1)$ gives $\omega_{13}(e_4)=\omega_{14}(e_3)$ and $(1,3,4)$ gives $\omega_{24}(e_1)=-(\lambda-\mu)\omega_{14}(e_3)$; with these, $(1,4,3)$ and $(2,4,1)$ are satisfied. Next, $(2,3,1)$ gives $\omega_{13}(e_2)=\omega_{12}(e_3)$, and $(1,3,3)$ gives the expression \eqref{eq:A4} for $\nu=\omega_{12}(e_3)$. Finally $(1,3,2)$ and $(1,2,3)$ give $e_1(\lambda)=(\lambda-\mu)\nu$, and $(1,4,4)$ gives $\omega_{14}(e_4)=-\nu$. Conversely, \eqref{eq:A1}--\eqref{eq:A5} make all the components above vanish.
\end{proof}

\begin{remark}
Compared with the Case~(iii) hypersurfaces studied in \cite{DerinYaqubTurgay2026}, the expressions for $e_1(\lambda)$ and $\omega_{24}(e_1)$ are considerably simpler and contain no terms of the form $\frac13(\lambda-\mu)^2(\cdots)$. This reflects the fact that $B^2=0$ here, while in Case~(iii) the nilpotent part of $S$ has order three.
\end{remark}

\subsection{The Levi-Civita connection and the Lie brackets}

Substituting Lemma~\ref{lem:LemmaA} into \eqref{eq:nabla} we obtain the Levi-Civita connection of $M$ in terms of $\nu$ and the free connection forms:
\begin{equation}\label{eq:LC}
\begin{array}{ll}
\nabla_{e_1}e_1=0, & \nabla_{e_1}e_2=-\omega_{23}(e_1)e_2-(\lambda-\mu)\,\omega_{14}(e_3)e_4,\\
\nabla_{e_1}e_3=\omega_{23}(e_1)e_3+\omega_{34}(e_1)e_4, & \nabla_{e_1}e_4=\omega_{34}(e_1)e_2-(\lambda-\mu)\,\omega_{14}(e_3)e_3,\\[3pt]
\nabla_{e_2}e_1=-\nu e_2, & \nabla_{e_2}e_2=0,\\
\nabla_{e_2}e_3=-\nu e_1+\omega_{34}(e_2)e_4, & \nabla_{e_2}e_4=\omega_{34}(e_2)e_2,\\[3pt]
\nabla_{e_3}e_1=-\omega_{13}(e_3)e_2-\nu e_3+\omega_{14}(e_3)e_4, & \nabla_{e_3}e_2=-\nu e_1-\omega_{23}(e_3)e_2+2\,\omega_{23}(e_4)e_4,\\
\nabla_{e_3}e_3=-\omega_{13}(e_3)e_1+\omega_{23}(e_3)e_3+\omega_{34}(e_3)e_4, & \nabla_{e_3}e_4=-\omega_{14}(e_3)e_1+\omega_{34}(e_3)e_2+2\,\omega_{23}(e_4)e_3,\\[3pt]
\nabla_{e_4}e_1=-\omega_{14}(e_3)e_2-\nu e_4, & \nabla_{e_4}e_2=-\omega_{23}(e_4)e_2,\\
\nabla_{e_4}e_3=-\omega_{14}(e_3)e_1+\omega_{23}(e_4)e_3+\omega_{34}(e_4)e_4, & \nabla_{e_4}e_4=\nu e_1+\omega_{34}(e_4)e_2 .
\end{array}
\end{equation}

\begin{corollary}\label{cor:brackets}
Under (A2)--(A4) the Lie brackets of the frame fields are
\begin{equation}\label{eq:brackets}
\begin{aligned}
[e_1,e_2]&=\big[(\mu-\lambda)\,\omega_{13}(e_3)-3\,\omega_{23}(e_1)\big]e_2+(\mu-\lambda)\,\omega_{14}(e_3)e_4,\\
[e_1,e_3]&=\omega_{13}(e_3)e_2+\big[(\mu-\lambda)\,\omega_{13}(e_3)-\omega_{23}(e_1)\big]e_3+\big[\omega_{34}(e_1)-\omega_{14}(e_3)\big]e_4,\\
[e_1,e_4]&=\big[\omega_{14}(e_3)+\omega_{34}(e_1)\big]e_2+(\mu-\lambda)\,\omega_{14}(e_3)e_3+\big[(\mu-\lambda)\,\omega_{13}(e_3)-2\,\omega_{23}(e_1)\big]e_4,\\
[e_2,e_3]&=\omega_{23}(e_3)e_2+\big[\omega_{34}(e_2)-2\,\omega_{23}(e_4)\big]e_4,\\
[e_2,e_4]&=\big[\omega_{34}(e_2)+\omega_{23}(e_4)\big]e_2,\\
[e_3,e_4]&=\omega_{34}(e_3)e_2+\omega_{23}(e_4)e_3-\omega_{34}(e_4)e_4 .
\end{aligned}
\end{equation}
\end{corollary}

\begin{proof}
This follows from $[e_i,e_j]=\nabla_{e_i}e_j-\nabla_{e_j}e_i$ and \eqref{eq:LC}.
\end{proof}

\begin{remark}
None of the brackets in \eqref{eq:brackets} has an $e_1$-component. Moreover, by the third line of \eqref{eq:brackets}, the distribution $\mathcal D=\spn\{e_1,e_4\}$ is involutive if and only if $\omega_{14}(e_3)=\omega_{34}(e_1)=0$.
\end{remark}

\section{Biconservative hypersurfaces}\label{sec:bicons}

\begin{proposition}\label{prop:bicons}
Let $M$ be a proper biconservative Lorentzian hypersurface of $\E^5_1$ satisfying (A2), and assume that $\nabla H$ is a principal direction corresponding to $\mu$, that is, $\nabla H\parallel e_1$. Then
\begin{enumerate}[label=\textup{(\roman*)}]
\item $\lambda=-\mu$, so that $H=-\mu/2$;
\item $e_1$ is geodesic, $\nabla_{e_1}e_1=0$;
\item $\lambda$ vanishes nowhere, that is, $U=M$;
\item $\Scal=0$ and $\Ric=\operatorname{diag}(-3\mu^2,\mu^2,\mu^2,\mu^2)\neq0$.
\end{enumerate}
In particular, $M$ satisfies (A3) with $f(t)=-t$ and (A4).
\end{proposition}

\begin{proof}
Since $\nabla H=e_1(H)e_1$ and $e_1(H)\neq0$, equation \eqref{eq:bicons} becomes $\big(2\mu+4H\big)e_1(H)e_1=0$, that is, $2\mu+(\mu+3\lambda)=0$. Hence $\lambda=-\mu$ and $H=\frac14(\mu+3\lambda)=-\mu/2$. Consequently $\nabla\mu=-2\nabla H$ is parallel to $e_1$, and Corollary~\ref{cor:geodesic} gives $\nabla_{e_1}e_1=0$. Since $\lambda\neq\mu=-\lambda$, the function $\lambda$ vanishes nowhere. The statement (iv) follows from Proposition~\ref{prop:Ricci} below with $\lambda+\mu=0$ and $\lambda\mu=-\mu^2$.
\end{proof}

\begin{remark}\label{rem:biconsconverse}
Conversely, let $M$ satisfy (A2)--(A4) with $\lambda=-\mu$. Then $H=-\mu/2$, and $\nabla H\parallel e_1$ by Corollary~\ref{cor:onlye1}. Hence $2S(\nabla H)+4H\nabla H=(2\mu+4H)\nabla H=0$, so $M$ is biconservative. Thus, within the class (A2)--(A4), the biconservative hypersurfaces are exactly those with $\lambda=-\mu$, and they are proper exactly where $e_1(\mu)\neq0$.
\end{remark}

\begin{remark}
If instead $\nabla H$ is a principal direction corresponding to $\lambda$, the same computation gives $2\lambda+\mu+3\lambda=0$, that is, $\mu=-5\lambda$. This case is not treated in this paper.
\end{remark}

\section{The Ricci operator}\label{sec:ricci}

The Ricci operator is determined pointwise by the Gauss equation. Substituting \eqref{eq:Gauss} into the definition of $\Ric$ we get, for any hypersurface of $\E^{n+1}_1$ with $\varepsilon=1$,
\begin{equation}\label{eq:RicS}
\Ric=(\tr S)\,S-S^2 .
\end{equation}

\begin{proposition}\label{prop:Ricci}
Let $M$ satisfy (A2) and put
\begin{equation}\label{eq:r1r2}
r_1=3\lambda\mu,\qquad r_2=2\lambda^2+\lambda\mu .
\end{equation}
Then the Ricci operator is given by
\begin{equation}\label{eq:Ric}
\Ric e_1=r_1e_1,\qquad \Ric e_2=r_2e_2,\qquad \Ric e_3=(\lambda+\mu)e_2+r_2e_3,\qquad \Ric e_4=r_2e_4,
\end{equation}
that is, $\Ric e_1=r_1e_1$ and $\Ric|_{e_1^\perp}=r_2\Id+(\lambda+\mu)B$. The matrix of $\Ric$ with respect to $\{e_1,e_2,e_3,e_4\}$, whose $j$-th column consists of the components of $\Ric e_j$, and the matrix of the Ricci tensor are, respectively,
\[
\Ric=\begin{pmatrix}r_1&0&0&0\\0&r_2&\lambda+\mu&0\\0&0&r_2&0\\0&0&0&r_2\end{pmatrix},
\]
\[
\big(\Ric(e_i,e_j)\big)=\begin{pmatrix}3\lambda\mu&0&0&0\\0&0&-r_2&0\\0&-r_2&-(\lambda+\mu)&0\\0&0&0&r_2\end{pmatrix}.
\]
The scalar curvature is
\begin{equation}\label{eq:Scal}
\Scal=r_1+3r_2=6\lambda(\lambda+\mu).
\end{equation}
Moreover:
\begin{enumerate}[label=\textup{(\roman*)}]
\item the characteristic polynomial of $\Ric$ is $(x-r_1)(x-r_2)^3$, and $(\Ric-r_2\Id)^2=0$ on $e_1^\perp$;
\item $r_1-r_2=2\lambda(\mu-\lambda)$, so $\Ric$ has two distinct eigenvalues exactly at the points of $U$;
\item if $\lambda+\mu\neq0$ at $p$, then $\Ric_p$ is non-diagonalizable and has the form of Case~\textup{(ii)}: with $f_2=\sqrt{|\lambda+\mu|}\,e_2$, $f_3=e_3/\sqrt{|\lambda+\mu|}$, $f_4=e_4$ we have $\ip{f_2}{f_3}=-1$ and
\[
\Ric f_2=r_2f_2,\qquad \Ric f_3=\delta f_2+r_2f_3,\qquad \Ric f_4=r_2f_4,\qquad \delta=\sgn(\lambda+\mu);
\]
\item if $\lambda+\mu=0$ at $p$, then $\Ric_p=\operatorname{diag}(-3\mu^2,\mu^2,\mu^2,\mu^2)$ is diagonalizable.
\end{enumerate}
Under (A2)--(A4) we have, in addition, $e_a(\Scal)=0$ for $a=2,3,4$.
\end{proposition}

\begin{proof}
We have $\tr S=\mu+3\lambda$ and
$S^2e_1=\mu^2e_1$, $S^2e_2=\lambda^2e_2$, $S^2e_3=2\lambda e_2+\lambda^2e_3$, $S^2e_4=\lambda^2e_4$. Hence, by \eqref{eq:RicS},
\begin{align*}
\Ric e_1&=(\mu+3\lambda)\mu e_1-\mu^2e_1=3\lambda\mu e_1,\\
\Ric e_3&=(\mu+3\lambda)(e_2+\lambda e_3)-2\lambda e_2-\lambda^2e_3=(\lambda+\mu)e_2+(2\lambda^2+\lambda\mu)e_3,
\end{align*}
and similarly $\Ric e_2=r_2e_2$, $\Ric e_4=r_2e_4$. The same result is obtained directly from \eqref{eq:Ricframe} and \eqref{eq:Gauss}; for instance, for $X=e_1$ the four terms are $R(e_1,e_1)e_1=0$, $R(e_1,e_4)e_4=\lambda\mu e_1$ and $R(e_1,e_2)e_3=R(e_1,e_3)e_2=-\lambda\mu e_1$. The matrix of the Ricci tensor follows from $\Ric(e_i,e_j)=\ip{\Ric e_i}{e_j}$, and $\Scal=\tr\Ric=r_1+3r_2$. Statements (i) and (ii) are immediate, and (iii) follows from $\Ric f_3=r_2f_3+(\lambda+\mu)e_2/\sqrt{|\lambda+\mu|}$. For (iv), $\lambda=-\mu$ gives $r_1=-3\mu^2$ and $r_2=\mu^2$. The last statement follows from Corollary~\ref{cor:onlye1}.
\end{proof}

\begin{remark}\label{rem:kernel}
Let $p\in M$. Since $\lambda\neq\mu$, the kernel of $\Ric_p$ detects the zeros of $\lambda$, $\mu$ and $\mu+2\lambda$:
\begin{itemize}
\item $\lambda=0$ if and only if $\dim\ker\Ric=3$; then $\Ric=\mu B\oplus0$ and $\ker\Ric=\spn\{e_1,e_2,e_4\}$;
\item $\mu=-2\lambda$ if and only if $\dim\ker\Ric=2$; then $\ker\Ric=\spn\{e_2,e_4\}$ is degenerate;
\item $\mu=0$ if and only if $\dim\ker\Ric=1$; then $\ker\Ric=\spn\{e_1\}$ is non-degenerate.
\end{itemize}
\end{remark}

We shall also use the operator $K(X):=R(X,e_1)e_1$. By \eqref{eq:Gauss}, for $X\perp e_1$,
\begin{equation}\label{eq:K}
K(X)=\mu\,SX,\qquad\text{that is,}\qquad Ke_2=\lambda\mu\,e_2,\quad Ke_3=\mu e_2+\lambda\mu\,e_3,\quad Ke_4=\lambda\mu\,e_4 .
\end{equation}

Finally, we need one component of the Gauss equation written in terms of the connection forms.

\begin{lemma}\label{lem:Gaussid}
Under (A2)--(A4),
\begin{equation}\label{eq:Gaussid}
e_4\big(\omega_{23}(e_4)\big)=-\tfrac12\Big(\lambda^2+\nu^2+4\,\omega_{23}(e_4)^2\Big).
\end{equation}
\end{lemma}

\begin{proof}
We compute $\ip{R(e_3,e_4)e_2}{e_4}$ in two ways. By \eqref{eq:Gauss},
\[
R(e_3,e_4)e_2=\ip{Se_4}{e_2}Se_3-\ip{Se_3}{e_2}Se_4=\lambda^2e_4,
\]
so $\ip{R(e_3,e_4)e_2}{e_4}=\lambda^2$. On the other hand, by \eqref{eq:LC} and \eqref{eq:brackets},
$\nabla_{e_4}e_2=-\omega_{23}(e_4)e_2$, $\nabla_{e_3}e_2=-\nu e_1-\omega_{23}(e_3)e_2+2\omega_{23}(e_4)e_4$ and $[e_3,e_4]=\omega_{34}(e_3)e_2+\omega_{23}(e_4)e_3-\omega_{34}(e_4)e_4$. A direct computation gives
\[
\ip{R(e_3,e_4)e_2}{e_4}=\ip{\nabla_{e_3}\nabla_{e_4}e_2-\nabla_{e_4}\nabla_{e_3}e_2-\nabla_{[e_3,e_4]}e_2}{e_4}=-2e_4\big(\omega_{23}(e_4)\big)-\nu^2-4\,\omega_{23}(e_4)^2 .
\]
Comparing the two expressions gives \eqref{eq:Gaussid}.
\end{proof}

\section{Intrinsic determination and uniqueness}\label{sec:uniqueness}

In this section we show that, when $U$ is dense, the shape operator is determined by the induced metric. We denote by $P=\ip{\cdot}{e_1}e_1$ the orthogonal projection onto $\spn\{e_1\}$.

\begin{proposition}\label{prop:Sintrinsic}
Let $M$ satisfy (A1), (A2), and assume that $U$ is dense in $M$. Then the following objects are determined by the induced metric $g$ alone:
\begin{enumerate}[label=\textup{(\roman*)}]
\item the line field $\spn\{e_1\}$, so that $e_1$ is intrinsic up to sign and $P$ is intrinsic;
\item the shape operator $S$;
\item the functions $\mu=\ip{Se_1}{e_1}$ and $\lambda=\frac13(\tr S-\mu)$, and the operator $B$.
\end{enumerate}
The assumptions (A3) and (A4) are not used here.
\end{proposition}

\begin{proof}
By Proposition~\ref{prop:Ricci}(ii) and $3r_2-r_1=6\lambda^2$, the set $U$ is the set of points where $\Ric$ has two distinct eigenvalues; in particular $U$ depends only on $g$. Let $p\in U$.

(a) The restriction $\Ric|_{e_1^\perp}$ has the single eigenvalue $r_2\neq r_1$. Hence $r_1$ is a simple eigenvalue of $\Ric_p$ with eigenspace $\spn\{e_1\}$. As $e_1$ is a spacelike unit vector, it is determined by $g$ up to sign, and $P$, $r_1$ and $r_2$ are intrinsic at $p$.

(b) From $r_1=3\lambda\mu$ and $3r_2-r_1=6\lambda^2$, the pair $(\lambda,\mu)$ is determined up to a common sign:
\[
\lambda=\pm\sqrt{(3r_2-r_1)/6},\qquad \mu=r_1/(3\lambda).
\]

(c) The operator $K$ is intrinsic and does not change under $e_1\mapsto-e_1$. By \eqref{eq:K} and Proposition~\ref{prop:Ricci}, $K=\mu S$ on $e_1^\perp$ and $\Ric-r_2\Id=(\lambda+\mu)B$ on $e_1^\perp$. At $p\in U$ at least one of $\mu$ and $\lambda+\mu$ is nonzero, since otherwise $\lambda=0$. Therefore
\begin{equation}\label{eq:Sformula}
S=\mu P+\frac1\mu\,K\circ(\Id-P)\quad(\mu\neq0),\qquad
S=\mu P+\lambda(\Id-P)+\frac1{\lambda+\mu}\,(\Ric-r_2\Id)\circ(\Id-P)\quad(\lambda+\mu\neq0).
\end{equation}
In both formulas the right-hand side changes sign under $(\lambda,\mu)\mapsto(-\lambda,-\mu)$. Hence $g$ determines $S_p$ up to sign.

(d) To remove the sign ambiguity, consider the candidate $-S_p$. Its nilpotent part on $e_1^\perp$ is $-B$, and by \eqref{eq:Bneg} $\ip{-BX}{X}=x_3^2$, which is positive for suitable $X$. On the other hand, every operator of the form \eqref{eq:S} satisfies $\ip{BX}{X}\le0$ on $e_1^\perp$. Hence exactly one of the two candidates has the form \eqref{eq:S}, and $S_p$ is uniquely determined by $g$.

(e) Since $S$ is continuous and $U$ is dense, $S$ is determined on all of $M$. Then $\mu=\ip{Se_1}{e_1}$, $\lambda=\frac13(\tr S-\mu)$ and $B=S|_{e_1^\perp}-\lambda\Id$ are determined as well, and $P$ extends continuously from $U$ to $M$.
\end{proof}

\begin{remark}
Contrary to the Case~(iii) hypersurfaces of \cite{DerinYaqubTurgay2026}, where $\lambda$ and $\mu$ are intrinsic only up to a simultaneous change of sign, here the sign is also determined: the inequality $\ip{BX}{X}\le0$ fixes the orientation of the unit normal which gives the form \eqref{eq:S}.
\end{remark}

Next we consider the adapted frame. Let $\{e_1,e_2,e_3,e_4\}$ be a frame in which $S$ has the form \eqref{eq:S}. For a smooth function $t$ put
\begin{equation}\label{eq:nullrotation}
e_1'=e_1,\qquad e_2'=e_2,\qquad e_3'=e_3+t\,e_4+\tfrac{t^2}{2}\,e_2,\qquad e_4'=e_4+t\,e_2 .
\end{equation}
A direct computation shows that $\{e_1',e_2',e_3',e_4'\}$ is again pseudo-orthonormal and that $S$ has the form \eqref{eq:S} with respect to it. Conversely, once $e_1$ is fixed, every frame in which $S$ has the form \eqref{eq:S} is obtained from a given one by \eqref{eq:nullrotation} followed by a change of the signs of $e_1$, of the pair $(e_2,e_3)$ and of $e_4$. Indeed, $e_2$ is determined up to sign by $B$, since $BX=x_3e_2$ and $\ip{BX}{X}=-x_3^2$; then $e_4'$ is a unit vector in $\ker B=\spn\{e_2,e_4\}$, and $e_3'$ is the unique null vector orthogonal to $e_1,e_4'$ with $\ip{e_2'}{e_3'}=-1$.

\begin{proposition}\label{prop:frame}
Let $M$ satisfy (A1)--(A4) and assume that $U$ is dense in $M$. Then:
\begin{enumerate}[label=\textup{(\roman*)}]
\item the set $\Omega_0=\{p\in M:\ \omega_{23}(e_4)(p)\neq0\}$ does not depend on the choice of the adapted frame, and it is intrinsic, open and dense in $M$;
\item on $\Omega_0$ the adapted frame can be chosen so that $\omega_{23}(e_3)=0$;
\item the adapted frame with $\omega_{23}(e_3)=0$ is determined by the metric $g$ up to the signs of $e_1$, of the pair $(e_2,e_3)$ and of $e_4$.
\end{enumerate}
\end{proposition}

\begin{proof}
Under \eqref{eq:nullrotation}, by \eqref{eq:LC} and $\nabla_{e_2}e_2=0$ we get $\nabla_{e_4'}e_2'=\nabla_{e_4}e_2=-\omega_{23}(e_4)e_2$ and $\nabla_{e_3'}e_2'=\nabla_{e_3}e_2+t\nabla_{e_4}e_2$, so that
\begin{equation}\label{eq:omega23transform}
\omega_{23}'(e_4')=\omega_{23}(e_4),\qquad \omega_{23}'(e_3')=\omega_{23}(e_3)+3t\,\omega_{23}(e_4).
\end{equation}
Changing the signs of $e_1$ or of the pair $(e_2,e_3)$ does not change $\omega_{23}(e_4)$, while changing the sign of $e_4$ changes its sign. Hence $\Omega_0$ is independent of the adapted frame. Since $S$ is intrinsic by Proposition~\ref{prop:Sintrinsic}, so are the adapted frames and $\Omega_0$. The set $\Omega_0$ is open by continuity. If $\omega_{23}(e_4)$ vanished on a non-empty open set $V$, then $e_4(\omega_{23}(e_4))=0$ on $V$, and Lemma~\ref{lem:Gaussid} would give $\lambda^2+\nu^2=0$, hence $\lambda=0$ on $V$; this contradicts the density of $U$. Therefore $\Omega_0$ is dense.

On $\Omega_0$, the choice $t=-\omega_{23}(e_3)/\big(3\,\omega_{23}(e_4)\big)$ in \eqref{eq:omega23transform} gives $\omega_{23}'(e_3')=0$, which proves (ii). This value of $t$ is the only one with this property, so the normalized frame is unique up to the sign changes listed above. Since the normalization uses only $S$ and $\nabla$, both determined by $g$, statement (iii) follows.
\end{proof}

We can now state the main result.

\begin{theorem}\label{thm:uniqueness}
Let $(\Omega,g)$ be a connected $4$-dimensional Lorentzian manifold and let $\psi,\tilde\psi\colon(\Omega,g)\to\E^5_1$ be two isometric immersions whose shape operators have the form \eqref{eq:S} with $\lambda\neq\mu$, and assume that $U=\{\lambda\neq0\}$ is dense in $\Omega$. Then there exists an isometry $\tau$ of $\E^5_1$ such that $\tilde\psi=\tau\circ\psi$.
\end{theorem}

\begin{proof}
The set $U$ depends only on $g$, so it is the same for both immersions. All the objects used in steps (a)--(d) of the proof of Proposition~\ref{prop:Sintrinsic}, namely $\Ric$, $K$, $P$, $r_1$ and $r_2$, are computed from $g$. Hence $\tilde S_p=\pm S_p$ for every $p\in U$, and step (d) forces $\tilde S_p=S_p$. By continuity $\tilde S=S$ on $\Omega$. Since both unit normals are spacelike, the second fundamental forms coincide, and the uniqueness part of Theorem~\ref{thm:fundamental} gives the isometry $\tau$.
\end{proof}

\begin{remark}
The proof of Theorem~\ref{thm:uniqueness} uses only the form \eqref{eq:S}, the condition $\lambda\neq\mu$ and the density of $U$. The assumptions (A3) and (A4) are needed only for the normalization of the frame in Proposition~\ref{prop:frame}.
\end{remark}

\section{Flat, minimal, linear Weingarten and biconservative hypersurfaces}\label{sec:consequences}

\begin{corollary}\label{cor:flat}
There is no Lorentzian hypersurface of $\E^5_1$ satisfying (A2) which is Ricci-flat. In particular, there is no flat one.
\end{corollary}

\begin{proof}
If $\Ric=0$, then by \eqref{eq:Ric} $\lambda+\mu=0$ and $3\lambda\mu=0$, hence $\lambda=\mu=0$, which contradicts $\lambda\neq\mu$. Since flatness implies $\Ric=0$, the second statement follows.
\end{proof}

\begin{corollary}\label{cor:minimal}
A Lorentzian hypersurface of $\E^5_1$ satisfying (A2) is minimal if and only if $\mu=-3\lambda$. In this case $\lambda$ vanishes nowhere, so $U=M$ and the density assumption holds automatically; moreover $\Scal=-12\lambda^2<0$, and (A3) holds with $f(t)=-t/3$. Consequently, Theorem~\ref{thm:uniqueness} applies to minimal hypersurfaces of the form \eqref{eq:S}.
\end{corollary}

\begin{proof}
We have $H=\frac14(\mu+3\lambda)$, so $H=0$ if and only if $\mu=-3\lambda$. Then $\lambda\neq\mu=-3\lambda$ means $\lambda\neq0$, and $\Scal=6\lambda(\lambda-3\lambda)=-12\lambda^2$.
\end{proof}

\begin{corollary}\label{cor:linWeingarten}
Let $a\neq0$, $b$, $c$ be constants. A linear Weingarten relation $a\lambda+b\mu=c$ is the special case $f(t)=(c-bt)/a$ of (A3); minimal hypersurfaces and hypersurfaces with constant mean curvature are special cases. If instead the linear Weingarten condition is taken between the mean curvature and the scalar curvature, $aH+b\,\Scal=c$, then by \eqref{eq:Scal}
\[
\frac a4\,(3\lambda+\mu)+6b\,\lambda(\lambda+\mu)=c,
\]
which is a relation of the form $W(\lambda,\mu)=0$ and satisfies (A3) on every open set where it can be solved for $\lambda$. In both cases the results of Sections~\ref{sec:structure}--\ref{sec:uniqueness} apply to linear Weingarten hypersurfaces with geodesic $e_1$.
\end{corollary}

\begin{corollary}\label{cor:biconsScal}
Let $M$ be as in Proposition~\ref{prop:bicons}. Then $M$ belongs to the class (A2)--(A4) with $f(t)=-t$, the density assumption holds automatically, and Theorem~\ref{thm:uniqueness} applies to $M$. Moreover $M$ has vanishing scalar curvature, although its Ricci tensor is nonzero.
\end{corollary}

\begin{proof}
This is Proposition~\ref{prop:bicons} together with Theorem~\ref{thm:uniqueness}.
\end{proof}

\section{Examples}\label{sec:examples}

In this section we construct hypersurfaces satisfying (A2)--(A4). The construction is the analogue of the classical construction of rotational hypersurfaces: the profile curve is kept, and the orbits of the rotation are replaced by a hypersurface of the de Sitter space $\Sph^4_1=\{x\in\E^5_1:\ip xx=1\}$ with non-diagonalizable shape operator. The same construction with a $3\times3$ Jordan block was used in \cite{DerinYaqubTurgay2026}.

\begin{proposition}\label{prop:construction}
Let $\hat\psi\colon N^3_1\to\Sph^4_1\subset\E^5_1$ be a Lorentzian hypersurface with unit normal $\hat\xi$ (tangent to $\Sph^4_1$) whose shape operator has the form
\[
\hat S=\lambda_0\Id+\hat B,\qquad \lambda_0\in\mathbb R\ \text{constant},\qquad \hat B\neq0,\quad \hat B^2=0,\quad \ip{\hat BX}{X}\le0 .
\]
Let $\alpha=(\varphi_1,\varphi_2)\colon I\to\mathbb R^2$ be a smooth curve parametrized by arc length with signed curvature $\kappa$, that is, $\varphi_1'=\cos\theta$, $\varphi_2'=\sin\theta$ and $\kappa=\theta'$. Consider
\begin{equation}\label{eq:psi}
\psi(x,p)=\varphi_1(x)\,\hat\psi(p)+\varphi_2(x)\,\hat\xi(p),\qquad (x,p)\in I\times N^3_1 .
\end{equation}
Then:
\begin{enumerate}[label=\textup{(\roman*)}]
\item $\psi$ is an immersion if and only if $\varphi_1-\lambda_0\varphi_2\neq0$ on $I$;
\item in this case $\xi=-\varphi_2'\hat\psi+\varphi_1'\hat\xi$ is a spacelike unit normal of $\psi$, $e_1=\partial_x$ is a unit geodesic vector field, $S\partial_x=\kappa\,\partial_x$, and on the vectors tangent to $N^3_1$
\[
S=\lambda\Id+\frac{\varphi_1\varphi_1'+\varphi_2\varphi_2'}{(\varphi_1-\lambda_0\varphi_2)^2}\,\hat B,\qquad
\lambda(x)=\frac{\varphi_2'(x)+\lambda_0\varphi_1'(x)}{\varphi_1(x)-\lambda_0\varphi_2(x)},
\]
where $\hat B$ is transported to $\psi$ by $d\psi$;
\item if $\varphi_1\varphi_1'+\varphi_2\varphi_2'>0$ and $\kappa\neq\lambda$, the shape operator of $\psi$ with respect to $\xi$ has the form \eqref{eq:S} with $\mu=\kappa$ and $\lambda$ as in \textup{(ii)}; if $\varphi_1\varphi_1'+\varphi_2\varphi_2'<0$, the same holds for the normal $-\xi$, with $(\mu,\lambda)$ replaced by $(-\kappa,-\lambda)$;
\item the functions $\lambda$ and $\mu$ depend only on $x$, $e_1$ is geodesic, and on every interval where $\kappa'\neq0$ there is a smooth $f$ with $\lambda=f(\mu)$. Hence $\psi$ satisfies (A2)--(A4) there.
\end{enumerate}
\end{proposition}

\begin{proof}
Since $\hat\xi$ is normal to $\hat\psi$ and tangent to $\Sph^4_1$, we have $\ip{\hat\psi}{\hat\psi}=\ip{\hat\xi}{\hat\xi}=1$, $\ip{\hat\psi}{\hat\xi}=0$, and $d\hat\xi(v)=-\hat Sv$ for $v\in TN$. Therefore
\[
\psi_x=\varphi_1'\hat\psi+\varphi_2'\hat\xi,\qquad d\psi(v)=\big(\varphi_1\Id-\varphi_2\hat S\big)v=\big((\varphi_1-\lambda_0\varphi_2)\Id-\varphi_2\hat B\big)v .
\]
The vector $\psi_x$ is a unit vector orthogonal to $TN$, and the operator $A:=(\varphi_1-\lambda_0\varphi_2)\Id-\varphi_2\hat B$ is invertible if and only if $\varphi_1-\lambda_0\varphi_2\neq0$, because $\hat B$ is nilpotent. This proves (i).

The vector $\xi=-\varphi_2'\hat\psi+\varphi_1'\hat\xi$ is a unit spacelike vector orthogonal to $\psi_x$ and to $TN$. Since $\psi_{xx}=\varphi_1''\hat\psi+\varphi_2''\hat\xi=\kappa\,\xi$, the curves $x\mapsto\psi(x,p)$ are geodesics of $M$ and $\bar\nabla_{\partial_x}\xi=-\kappa\psi_x$, so $S\partial_x=\kappa\partial_x$. For $v\in TN$ we have $\bar\nabla_v\xi=-\varphi_2'v-\varphi_1'\hat Sv$, hence $S\big(d\psi(v)\big)=(\varphi_2'+\varphi_1'\hat S)v$. As all operators involved are polynomials in $\hat B$ and $\hat B^2=0$,
\[
(\varphi_2'+\varphi_1'\hat S)A^{-1}=\frac{\varphi_2'+\lambda_0\varphi_1'+\varphi_1'\hat B}{\varphi_1-\lambda_0\varphi_2}\Big(\Id+\frac{\varphi_2}{\varphi_1-\lambda_0\varphi_2}\hat B\Big)
=\lambda\Id+\frac{\varphi_1\varphi_1'+\varphi_2\varphi_2'}{(\varphi_1-\lambda_0\varphi_2)^2}\hat B,
\]
which proves (ii).

Put $c=(\varphi_1\varphi_1'+\varphi_2\varphi_2')/(\varphi_1-\lambda_0\varphi_2)^2$. The nilpotent part of $S$ on $\psi_x^\perp$ is $B=c\,\hat B$, so $B^2=0$, $B\neq0$ if and only if $c\neq0$, and $B$ has rank one. For $v\in TN$, since $A$ is self-adjoint and $\ip{\hat Bv}{\hat Bv}=\ip{v}{\hat B^2v}=0$,
\[
\ip{B\,d\psi(v)}{d\psi(v)}=c\,\ip{A\hat Bv}{Av}=c\,\ip{\hat Bv}{A^2v}=c\,(\varphi_1-\lambda_0\varphi_2)^2\ip{\hat Bv}{v}.
\]
Hence $\ip{BX}{X}\le0$ when $c>0$, and $\ip{BX}{X}\ge0$ when $c<0$. In the first case $S$ has the form \eqref{eq:S} in a suitable pseudo-orthonormal frame with $e_1=\partial_x$; in the second case the same holds for $-S$, which is the shape operator with respect to $-\xi$. This proves (iii). Finally, $\lambda$ and $\mu=\kappa$ depend only on $x$, and where $\kappa'\neq0$ we may write $x$ as a function of $\mu$, which gives (iv).
\end{proof}

We now give an explicit hypersurface $\hat\psi$ with $\lambda_0=0$. Consider the null curve
\[
\gamma(s)=\tfrac1{\sqrt2}\big(\sinh s,\cosh s,\cos s,\sin s\big)
\]
in the de Sitter space $\Sph^3_1\subset\E^4_1$, and the null vector field
\[
\beta(s)=\gamma'''(s)=\tfrac1{\sqrt2}(\cosh s,\sinh s,\sin s,-\cos s).
\]
Then $\ip{\gamma}{\beta}=\ip{\beta}{\beta}=0$ and $\ip{\gamma'}{\beta}=-1$, so the ruled surface
\[
X(s,u)=\gamma(s)+u\,\beta(s)=\tfrac1{\sqrt2}\big(\sinh s+u\cosh s,\ \cosh s+u\sinh s,\ \cos s+u\sin s,\ \sin s-u\cos s\big)
\]
lies in $\Sph^3_1$. Its induced metric is $u^2ds^2-2\,ds\,du$, its unit normal in $\Sph^3_1$ is
\[
C(s)=\tfrac1{\sqrt2}\big(-\sinh s,-\cosh s,\cos s,\sin s\big),
\]
and its shape operator satisfies $\hat S_\Sigma\partial_s=\partial_u$, $\hat S_\Sigma\partial_u=0$. Thus $X$ is a Lorentzian ruled surface of $B$-scroll type in $\Sph^3_1$ whose shape operator is non-zero and nilpotent.

\begin{example}\label{ex:fibre}
Let $\Sph^3_1=\Sph^4_1\cap\{x_5=0\}$ and define
\[
\hat\psi(s,u,\vartheta)=\big(\cos\vartheta\,X(s,u),\ \sin\vartheta\big),\qquad \hat\xi(s,u,\vartheta)=\big(C(s),\,0\big),\qquad |\vartheta|<\tfrac\pi2 .
\]
A direct computation gives the induced metric $\cos^2\vartheta\,(u^2ds^2-2\,ds\,du)+d\vartheta^2$, which is Lorentzian, and
\[
\hat S\partial_s=\frac1{\cos\vartheta}\,\partial_u,\qquad \hat S\partial_u=0,\qquad \hat S\partial_\vartheta=0 .
\]
Hence $\hat S=\hat B$ with $\hat B\neq0$, $\hat B^2=0$, that is, $\lambda_0=0$. Moreover $\ip{\hat B\partial_s}{\partial_s}=-\cos\vartheta<0$, so $\ip{\hat BX}{X}\le0$. Thus $\hat\psi$ satisfies the hypotheses of Proposition~\ref{prop:construction}.
\end{example}

\begin{corollary}\label{cor:explicit}
Let $\alpha=(\varphi_1,\varphi_2)$ be a curve parametrized by arc length with $\varphi_1\neq0$, $\varphi_1\varphi_1'+\varphi_2\varphi_2'>0$, $\kappa'\neq0$ and $\kappa\neq\varphi_2'/\varphi_1$. Then
\[
\psi(x,s,u,\vartheta)=\varphi_1(x)\big(\cos\vartheta\,X(s,u),\ \sin\vartheta\big)+\varphi_2(x)\big(C(s),\,0\big)
\]
is a Lorentzian hypersurface of $\E^5_1$ satisfying (A2)--(A4), with
\[
\mu=\kappa,\qquad \lambda=\frac{\varphi_2'}{\varphi_1},\qquad e_1=\partial_x .
\]
Its shape operator satisfies $S\partial_s=\lambda\partial_s+\dfrac{\varphi_1\varphi_1'+\varphi_2\varphi_2'}{\varphi_1^2\cos\vartheta}\,\partial_u$, $S\partial_u=\lambda\partial_u$, $S\partial_\vartheta=\lambda\partial_\vartheta$. In particular, the minimal members of this family correspond to the curves with $\kappa=-3\varphi_2'/\varphi_1$, and the biconservative members (Remark~\ref{rem:biconsconverse}), for which $\mu=-\lambda$, to the curves with $\kappa=-\varphi_2'/\varphi_1$; in both cases this is a second order ordinary differential equation for $\alpha$, whose local solutions satisfying the conditions above give members of the class.
\end{corollary}

\begin{proof}
This is Proposition~\ref{prop:construction} with $\lambda_0=0$ applied to Example~\ref{ex:fibre}.
\end{proof}

\begin{remark}
The set $U=\{\lambda\neq0\}$ for the hypersurface in Corollary~\ref{cor:explicit} is $\{\varphi_2'\neq0\}$. It is dense unless $\alpha$ contains a segment of a horizontal line, so Theorem~\ref{thm:uniqueness} applies to these hypersurfaces in general.
\end{remark}

\section*{Acknowledgements}
Z\"ulal Derin Yaqub is supported by the T\"UB\.ITAK 2218 National Postdoctoral Research Fellowship Program (project no.~123C433), hosted at Istanbul Technical University.

\section*{Declarations}
\noindent\textbf{Conflict of interest.} The authors declare that they have no competing interests.\\
\textbf{Data availability.} Not applicable; no datasets were generated or analysed.\\
\textbf{Author contributions.} All authors contributed to the conception, analysis and writing of the manuscript and approved the final version.

\end{document}